\documentclass[preprint,12pt,nopreprintline]{elsarticle}
\usepackage{lmodern}
\usepackage{amsmath,amsthm}
\usepackage[english]{babel}
\usepackage{amssymb, enumerate,latexsym}

\newcommand{\infixor}{\text{ or }}
\newcommand{\mathi}{\mathrm{i}}

\newcommand{\tmop}[1]{\ensuremath{\operatorname{#1}}}
\newenvironment{enumeratenumeric}{\begin{enumerate}[1.] }{\end{enumerate}}

\newenvironment{proof*}[1]{\noindent\textbf{#1\ }}{\hspace*{\fill}$\Box$\medskip}
\newtheorem{corollary}{Corollary}
\newtheorem{lemma}{Lemma}
\newtheorem{proposition}{Proposition}
{\theoremstyle{remark}\newtheorem{remark}{Remark}}
\newtheorem{Theorem }{Theorem }
\newcounter{nntheorem}

\newtheorem{Theorem *}[nntheorem]{Theorem }

\newcommand{\dd}{ \mathop{}\!\mathrm{d}}

\journal{Journal of Differential Equations}
\ifdefined
\fi

\begin{document}
\begin{frontmatter}

\title{H\"older continuity determines the completeness of solution for Duffing equations with polynomial potentials}

\author{Sixian Lai}
\ead{laisixian@foxmail.com}
\affiliation{organization={Nanjing University},
             addressline={Gulou Campus, 22 Hankou Road, Gulou~District},
             city={Nanjing},
             statesep={}, state={Jiangsu},
             postcode={210093},
             country={China}}

\begin{abstract}
We determine the sharp H\"older threshold for global existence in the Duffing equation
\[
 \ddot x+x^{2n+1}+f(t)x^k=0,
 \qquad f\in C^0(\mathbb R/\mathbb Z),\quad 0\le k\le 2n.
\]
For $k\le n+1$, every solution exists for all time. For $n+2\le k\le 2n$,
the same conclusion holds if $f\in C^{0,\lambda_k}$, where
$\lambda_k=(k-n-1)/n$. For every $0<\gamma<\lambda_k$, we construct a
periodic coefficient $f\in C^{0,\gamma}$ for which a solution blows up in
finite time. We also obtain analogous H\"older thresholds for a broader class
of restoring forces and perturbations.
\end{abstract}

\end{frontmatter}

\section{Introduction}

We focus on the dynamic behavior of the following Duffing-type equation:
  \begin{equation}
    \ddot{x} + x^{2 n + 1} + \sum^{k}_{i = 0} x^i f_i (t) = 0 \label{11},
  \end{equation}
where $n\geq 1$ and $0\leq k\leq 2n$ are integers, $f_i \in C^0(S^1)$  with initial conditions $\left\{ \begin{array}{c}
  x (0) = x_0\\
  \dot{x} (0) = v_0
\end{array} \right.$. Some backgrounds and preceding results can be found in
\cite{MR1736994}.

Littlewood \cite{little} asked under what conditions all solutions of
$\ddot x+g(x)=p(t)$ are bounded. For the cubic equation
$\ddot x+2x^3=p(t)$ with periodic forcing, Morris \cite{morris} used
Moser's twist theorem \cite{kam} to construct invariant curves and prove
that every solution is bounded.

Dieckerhoff and Zehnder \cite{zen} extended the invariant curve method to
polynomial perturbations with periodic coefficients. They proved that all
solutions of \eqref{11} are bounded if the coefficients are sufficiently
smooth. Laederich and Levi \cite{ll} showed that $C^{5+\epsilon}$
regularity, with $\epsilon>0$, suffices independently of the degree.
For every $n\geq1$ and $\beta>0$, Liu \cite{liu} proved that all solutions
of $\ddot x+\beta x^{2n+1}+a(t)x=p(t)$ are bounded when both $a$ and $p$
are continuous and $1$-periodic. For the full polynomial equation,
Wang and You \cite{wyou} and Yuan \cite{yuan} proved boundedness under
the degree-dependent assumptions
\[
  f_i\in C^1(S^1)\quad (0\leq i\leq n),\qquad
  f_i\in C^2(S^1)\quad (n+1\leq i\leq 2n).
\]

On the other side, the smoothness requirement for the coefficients of higher-order terms does affect the  \textit{Lagrangian stability} of the solution of the equation.
 
Since the function $f$ is continuous, there exists a unique solution of the initial problem
 in a neighborhood of $t = t_0 = 0$. 
However, there are still two possible situations of the solution that might violate the \textit{Lagrangian stability}:
First, the solution exists \( \forall t \in \mathbb{R} \), but it's unbounded. Levi and You \cite{ly} construct a counter-example of this type with a discontinuous coefficient \( f \), which
slightly violates our assumption on \( f \) to be continuous.
Second, the solution might be \textit{incomplete}, i.e., the solution blows up (also referred to as \textit{diverges} in later content)
when approaching some specific time $t_1$. Here blow-up means that
$|x(t)|+|\dot x(t)|\to\infty$ at a finite endpoint of the maximal interval of existence.
Wang \cite{MR1736994}   constructs a counter-example of this type with $f$
is merely continuous. 

This paper extends these results  by connecting the existence of a  solution that blows up in finite time with the
H\"{o}lder continuity of $f$. We give a sufficient condition on the H\"{o}lder
continuity of $f$ to ensure the \textit{ completeness} of the equation,
 and construct a counter-example
 which shows that the former condition is optimal in terms of 
H\"{o}lder continuity. This result provides a comprehensive description of the
behavior of the equation in any finite interval of time, paving the way for
future research on more precise conditions of the \textit{Lagrangian stability}
about this equation.

For clarity, we first investigate the equation:
\begin{equation}
  \ddot{x} + x^{2 n + 1} + x^k f (t) = 0 \label{1},
\end{equation}
 where $k \leq 2n$ and $f \in C^0(S^1)$  with initial conditions $\left\{ \begin{array}{c}
  x (0) = x_0\\
  \dot{x} (0) = v_0
\end{array} \right.$.

\begin{Theorem }[complete]
  \label{t1}Let $f$ be a $\lambda$-H\"{o}lder continuous function and
  $\lambda \geqslant \frac{k - n - 1}{n}$, then equation
  \eqref{1} is complete. For $k\leq n+1$, continuity of $f$ suffices.
\end{Theorem }

\begin{Theorem }[blow-up]
  \label{t2}For every $0<\lambda<(k-n-1)/n$, there exist a $1$-periodic
  $\lambda$-H\"{o}lder continuous function $f$ with $\|f\|_{C^0}\leq1$
  and initial data $(x(0),\dot x(0))=(x_0,v_0)$ such that the solution
  of \eqref{1} satisfies
  \[
    |x(t)|+|\dot x(t)|\longrightarrow\infty \qquad\text{as }t\uparrow1.
  \]
\end{Theorem }

We end this section by sketching an outline of the proof of the Theorem 
\ref{t1} and Theorem \ref{t2}.

The idea is to estimate the ``energy'' and the average ``power''
during the process.
It's well known that if a positive function $e = e(t)$ satisfies a superlinear equation (for example, $e'(t) \geq e^2$) then $e (t)$ will
diverge in a specific time $t_1 \in \mathbb{R}$, while the opposite (for example, $e'(t) \leq e^{\frac{1}{2}}$)  implies $e (t)$ exists and remains bounded in
any bounded time interval. But it's hard to estimate the change of energy unless at
some special times (in the following proofs, time $t^{(i)}$ where $x(t^{(i)}) = 0$). Thus, we need a discrete version of this idea. We formalize this idea in
Lemma \ref{l3}, which will be proven in Section 3.

To prove Theorem \ref{t1}, we estimate the change in energy between
consecutive zeros and apply Lemma \ref{l3}(1) to show that every solution
exists for all time.

Conversely, to construct a solution that blows up at time $t_1$, we let the function
$f (t)$ change according to $x (t)$ and $\dot{x} (t)$. 
On each excursion we apply a force in the direction of motion while the
particle moves away from zero. We set the force of the perturbation equal
to zero before the turning point and throughout the return. Its magnitude
and duration are chosen so that $f$ is $\lambda$-H\"{o}lder continuous and
the energy gain is large enough to apply the second part of Lemma \ref{l3}.

\section{The preliminaries}

There is a physical model that corresponds to equation \eqref{1}. Let a unit mass particle move along the x-axis, and the force on the particle at position
$\xi$ and time $\tau$ is  $F(\xi,\tau) = - \xi^{2 n + 1} - \xi^k f (\tau)$, then the
position of the particle $x (t)$ satisfies the equation \eqref{1}.

Assuming $x (t) $ satisfies the equation \eqref{1} with
initial conditions $\left\{ \begin{array}{l}
   x (0) = 0\\
   \dot{x} (0) = v_0
\end{array} \right.$, then $\forall l\in \mathbb{R},  \tilde{x} (t) = l  x (l^n t)$ satisfies
the equation:
\begin{equation}
  \ddot{x} + x^{2 n + 1} + x^k l^{2 n + 1 - k} f (l^n t) = 0 \label{2} 
\end{equation}
with initial conditions \( \left\{ \begin{array}{l}
    {x} (0) = 0\\
    \dot{{x}} (0) = l^{n + 1} v_0
  \end{array} \right. . \)

Thus, without loss of generality, we can set the period of $f$ to 1. In the
following, the period of $f$ is always 1.

For $v_0>0$, take $l=v_0^{-1/(n+1)}$ and write
\[
 \tilde{x}(t)=v_0^{-1/(n+1)}x(v_0^{-n/(n+1)}t).
\]
Then $\tilde{x}(0)=0$, $\dot{\tilde{x}}(0)=1$, and the scaled equation is
\begin{equation}
  \ddot{x} + x^{2 n + 1} + x^k v_0^{- \frac{2 n + 1 - k}{n + 1}} f \left(
  v_0^{- \frac{n}{n + 1}} t \right) = 0. \label{3}
\end{equation}
When $v_0$ is large enough, $\tilde{x} (t)$ will be close to 
$\bar{x} (t)$, the  solution of unpreturbed equation
\begin{equation}
  \ddot{{x}} +{x}^{2 n + 1} = 0
\end{equation}
with initial conditions $\left\{ \begin{array}{c}
    {x} (0) = 0\\
    \dot{{x}} (0) = 1
  \end{array} \right..$
Clearly,  $\bar{x} (t)$ is a smooth periodic function of variable $t$.
Let $X$ be the maximum of $\bar{x} (t)$ and $T$ be the period of it.

We denote $u=\Omega(v)$ when $u/v\to 1$ in the limit under consideration.
On any fixed interval of scaled time, equation \eqref{3} gives
$\|\tilde x-\bar x\|_{C^1}\to 0$ as $v_0\to\infty$, uniformly for
$\|f\|_{C^0}\le M$. Indeed, on a fixed neighborhood of the free orbit
the perturbation is $O(v_0^{-(2n+1-k)/(n+1)})$. Gronwall's inequality
up to the first exit gives the same bound for the difference in position
and velocity, and hence excludes such an exit.

Let $t_0$ be the time when $x$ first returns to position 0 after leaving position 0 at
time 0. And let $x_0$ be the maximum of $| x (t) |$ on time interval $[0,
t_0]$. 
Scaling back from $\tilde{x} (t)$, we now have following estimates:
\begin{enumeratenumeric}
  \item \label{estimate}$x(t)=v_0^{1/(n+1)}
  \bigl(\bar x(v_0^{n/(n+1)}t)+o(1)\bigr)$.

  \item $\dot x(t)=v_0\bigl(\dot{\bar x}(v_0^{n/(n+1)}t)+o(1)\bigr)$.

  \item Returning time $t_0=\frac{T}{2}\Omega(v_0^{-n/(n+1)})$.

  \item Distance $x_0 = X \Omega \left( v_0^{\frac{1}{n + 1}} \right)$.
  
  \item The velocity $\dot{x} (t)$ is bounded on the time interval $[0, t_0]$.
  
  \item Uniform continuity with respect to time: $\forall \varepsilon > 0, \exists
  \delta > 0$ ,such that if $t, t' \in [0, t_0]$, $| t - t' | < \delta t_0$, we have $|
  x (t) - x (t') | < \varepsilon x_0$.
\end{enumeratenumeric}

At a finite maximal right endpoint $t_*$, the energy
\[
 E(t)=\frac{\dot x(t)^2}{2}+\frac{x(t)^{2n+2}}{2n+2}
\]
tends to infinity. Otherwise a sequence of phase points approaching $t_*$
would lie in a compact set and the local existence theorem would extend
the solution beyond $t_*$. Such a solution crosses zero infinitely often.
Indeed, starting at any time $s$ of large energy, put
$R=(2E(s))^{1/(2n+2)}$ and rescale by $x(s+R^{-n}u)/R$.
The initial phase lies on the free orbit of energy $1/2$. On two free
periods the preceding comparison is uniform over this orbit, and the
free solution attains both $X$ and $-X$. The rescaled solution therefore
exists on that interval and crosses zero. Starting arbitrarily close to
$t_*$ proves the assertion. We may translate one of these zeros to time zero.

We define $t^{(i)}$ as the time when the particle $x (t)$ passes the
position 0 the $i^{\tmop{th}}$ time, clearly $t^{(0)} = 0$. Let $x_{\mathi}$
be the position where $| x (t) |$ reaches the maximum during $t \in
[t^{(\mathi)}, t^{(i + 1)}]$, \ $t_i = t^{(i + 1)} - t^{(i)}$ and $v_i =
\dot{x} (t^{(i)})$, $E^{(i)} = \frac{1}{2} v_i^2$, $E_i = E^{(i + 1)} -
E^{(i)}$. Notice that the definition of $v_0$ coincides with the definition of
the initial velocity.


For large initial velocity \( v_0 \), the moving pattarn of the particle \( x \)  follows that of \( \bar{x} \). It starts moving forward at high speed close to $v_0$ and 
gradually slows down until reaching the furthest position $x_0$, then moves back
to position 0.

\begin{proposition}
  \label{p4}  Let $ \Vert f \Vert_{C_0} < M$ ,then $\exists N > 0$ s.t. $\forall v_0 > N$, $x
  (t)$, $t_0$ and $x_0$ \ just defined as above, then $\exists t' \in [0,
  t_0]$, $\dot{x} (t) \left\{ \begin{array}{l}
    > 0 \quad, t \in [0, t')\\
    = 0 \quad, t = t'\\
    < 0 \quad, t \in (t', t_0]
  \end{array} \right.$.
\end{proposition}

\begin{proof*}{Proof.}
  After the scaling, we only need to prove a similar result in the equation
  \[ \ddot{x} + x^{2 n + 1} + x^k v_0^{- \frac{2 n + 1 - k}{n + 1}} f \left(
     v_0^{- \frac{n}{n + 1}} t \right) = 0, \quad \left\{ \begin{array}{c}
       x (0) = 0\\
       \dot{x} (0) = 1
     \end{array} \right. . \]
  Term $x^k v_0^{- \frac{2 n + 1 - k}{n + 1}} f \left( v_0^{- \frac{n}{n + 1}}
  t \right)$ is a small  perturbation for $v_0$ large enough.
  Away from a small neighborhood of $T/4$, the free velocity has a
  fixed nonzero sign on either side of the turn up to and slightly past
  the first return at $T/2$. In that neighborhood the position is bounded
  away from zero and the scaled acceleration is strictly negative.
  The $C^1$ estimate therefore gives exactly one turn and a first return
  at scaled time $T/2+o(1)$. For negative initial velocity apply the same
  argument to $-x$, whose coefficient is $(-1)^{k+1}f$.
\end{proof*}

Now, we let $t^{(i + 0.5)}$ represent the time when $x (t)$ reaches
$x_{\mathi}$ during $t \in [t^{(\mathi)}, t^{(i + 1)}]$.

Based on the preceding analysis, we can describe blow-up in terms of either
position or velocity.

\begin{proposition}
  On any interval of existence, $x(t)$ is unbounded if and only if
  $\dot{x}(t)$ is unbounded.
\end{proposition}

\begin{proof*}{Proof.}
  On a bounded interval, bounded velocity gives bounded position.
  Conversely, bounded position bounds $\ddot x$ by \eqref{1}, and hence
  bounds $\dot x$. On an unbounded interval, if $x$ is bounded then
  $\ddot x$ is again bounded. On each unit subinterval the mean value
  theorem gives a point with $|\dot x|\leq2\sup|x|$, so $\dot x$ is bounded
  throughout. Conversely, if $|\dot x|\le M$ and $|x|$ is arbitrarily
  large, there is a unit subinterval on which $x$ has constant sign and
  $|x|$ is arbitrarily large throughout. Since $k\le2n$ and $f$ is bounded,
  \eqref{1} then gives $\ddot x$ of constant sign and $|\ddot x|>2M$ there,
  which is impossible.
\end{proof*}

Thus at a finite blow-up time the energies $E^{(i)}=v_i^2/2$ at the
successive zeros tend to infinity.

\section{Proof of a key lemma}

We now present an important lemma and prove it.

\begin{lemma}
  \label{l3}For positive arrays
  \[ \begin{array}{c}
       E^{(0)}, E^{(1)}, E^{(2)}, \ldots \ldots\\
       t_0, t_1, t_2, \ldots \ldots
     \end{array} \]
write $e_i=E^{(i+1)}-E^{(i)}$. Then the following statements hold.
\begin{enumerate}
  \item If $E^{(i)}\to\infty$ and $\exists 0 < C^{\ast} < \infty$, $\lambda \leqslant 1$, 
  such that $$\frac{E^{(i + 1)} - E^{(i)}}{t_i} < C^{\ast} (E^{(i)})^{\lambda},$$
  then $\sum_{i = 0}^{\infty} t_i = \infty$.
  
  \item If $\exists 0 < C_{\ast} < C^{\ast} < \infty$, $\lambda,
  \mu > 0$, $\lambda + \mu > 1$,
  such that $$\left\{ \begin{array}{l}
    C_{\ast} (E^{(i)})^{\lambda} < E^{(i + 1)} - E^{(i)}\\
    t_i < C^{\ast} (E^{(i)})^{- \mu}
  \end{array} \right.,$$ then $\sum_{i = 0}^{\infty} t_i < \infty
  $ and $\sum_{i = 0}^{\infty} e_i = \infty$.
\end{enumerate}
\end{lemma}

\begin{proof*}{Proof of Lemma \ref{l3}(1).}
  Take $N$ such that $E^{(i)}\geq 1$ for $i\geq N$. Since $\lambda\leq 1$,
  the assumed inequality gives $E^{(i+1)}\leq E^{(i)}(1+C^{\ast}t_i)$.
  Multiplying from $i=N$ to $m-1$, we obtain
  \[
    E^{(m)}\leq E^{(N)}
       \exp\left(C^{\ast}\sum_{i=N}^{m-1}t_i\right).
  \]
  Since $E^{(m)}\to\infty$, the sum of the $t_i$ diverges.
\end{proof*}

\begin{proof*}{Proof of Lemma \ref{l3}(2).}

  We divide the proof into 3 situations:
  \begin{enumeratenumeric}
    \item $\lambda = 1.$
    
 First,
    \[ E^{(i + 1)} = E^{(i)} + e_i > (1 + C_{\ast}) E^{(i)} \geq (1 +
       C_{\ast})^{i+1} E^{(0)} . \]
    And we have
    \[ t_i < C^{\ast} (E^{(i)})^{- \mu} \leq C^{\ast} (E^{(0)})^{- \mu}  [(1 +
       C_{\ast})^{- \mu}]^i . \]
    Then,
    \[ \sum_{i = 0}^{\infty} t_i < C^{\ast} (E^{(0)})^{- \mu} \frac{1}{1 - (1
       + C_{\ast})^{- \mu}} < \infty . \]
    \item $\lambda > 1$.
    
    Since $\lim_{i \rightarrow \infty} E^{(i)} = \infty$ (if not, then $\{ e_i
    \}$ has a common lower bound greater than $0$,  which leads to a contradiction),
    without loss of generality we let $E^{(0)} > 1$. And we have
    \[ E^{(i + 1)} > E^{(i)} + C_{\ast} (E^{(i)})^{\lambda} > (1 + C_{\ast})
       E^{(i)} . \]
    Then the proof is similar to situation 1.
    
    \item $\lambda < 1$.
    Again $E^{(i)}\to\infty$ since $e_i>C_\ast(E^{(0)})^\lambda$.
    For $H=2^j E^{(0)}$, consider the indices with $H\leq E^{(i)}<2H$.
    Successive energies in this interval differ by at least $C_\ast H^\lambda$,
    so there are at most $1+C_\ast^{-1} H^{1-\lambda}$ such indices.
    Their total time is at most
    $C^\ast H^{-\mu}(1+C_\ast^{-1}H^{1-\lambda})$.
    Summing over $j\geq0$ gives a finite sum because $\mu>0$ and
    $\lambda+\mu>1$.
  \end{enumeratenumeric}
\end{proof*}

\begin{remark}
  If we know
  \[ C_{\ast} (E^{(i)})^{\lambda} < e_i < C^{\ast} (E^{(i)})^{\lambda},
    \]
    and
  \[ C_{\ast} (E^{(i)})^{- \mu} < t_i < C^{\ast} (E^{(i)})^{- \mu} . \]
  Then, the behavior of $E^{(i)}$ and $t^{(i)}$ can be precisely depicted
  (which lies between a function and its constant multiple).
\end{remark}

\section{Proof of the completeness}

With the help of Lemma \ref{l3}, the proof of the \textit{completeness} is quite
straightforward.

\begin{proof*}{Proof of Theorem \ref{t1}.}
  Suppose that a solution blows up at a finite right endpoint. Then
  $E^{(i)}\to\infty$ and $\sum_i t_i<\infty$. For every sufficiently large
  $i$, Proposition \ref{p4} and the return-time estimate give
  \[
    t_i>\tfrac14 T|v_i|^{-n/(n+1)},\qquad
    |x_i|<2X|v_i|^{1/(n+1)}.
  \]
  Let $t_{\rm out}(\xi)$ and $t_{\rm ret}(\xi)$ denote the times
  when the particle passes $\xi$ on the outward and return branches.
  Since $\dot E=-f(t)x^k\dot x$, the net work on this excursion is
  \[
    E_i=\int_0^{x_i}\xi^k
      \bigl[f(t_{\rm ret}(\xi))-f(t_{\rm out}(\xi))\bigr]\,\dd\xi .
  \]
  The two times differ by at most $t_i$. If $M$ is a H\"{o}lder constant
  for $f$, it follows that
  \[
    |E_i|\leq \frac{M}{k+1}t_i^\lambda|x_i|^{k+1},\qquad
    \frac{|E_i|}{t_i}\leq C |v_i|^{(k+1+n(1-\lambda))/(n+1)}
                      \leq C' E^{(i)} .
  \]
  The last inequality uses $\lambda\geq(k-n-1)/n$. For $k\leq n+1$,
  continuity alone suffices in this calculation, using $\lambda=0$ and
  $M=2\|f\|_{C^0}$. Applying Lemma \ref{l3}(1) with exponent $1$ to
  all these consecutive excursions gives $\sum_i t_i=\infty$, a
  contradiction. The same argument applies after reversing time.
\end{proof*}

\section{Proof of the blow-up}
In this section, we prove Theorem \ref{t2} by an explicit construction of a
function $f$ adapting the initial value which makes $x(t)$ blow up when it approaches a given time $t^{(\infty)}$. 
But first, we shall prove a similar result which does not require $f$, which is represented by $\varphi$ in this situation, to be
periodic. 
We shall then take a tail of this construction, translate it and extend
the coefficient by zero to obtain the required periodic function.

\begin{Theorem }
  \label{t6}For any $0<\lambda < \frac{k - n - 1}{n}$, there exists a $
  \lambda$-H\"{o}lder continuous function $f$ defined on $t \in [0,
  t^{(\infty)}]$ satisfying $\Vert f \Vert_{C^0} \leqslant 1$ and initial value
  $\left\{ \begin{array}{l}
    x (0) = 0\\
    \dot{x} (0) = v_0
  \end{array} \right.$, such that the solution of equation $\eqref{1}$ \ $x (t)$
  blows up as ${t \rightarrow t^{(\infty)}}$.
\end{Theorem }

\begin{remark}
  We define $f$ inductively between consecutive zeros, on the intervals
  $[t^{(i)},t^{(i+1)}]$. We then prove that these zeros accumulate in
  finite time and that $f$ is $\lambda$-H\"{o}lder continuous up to
  $t^{(\infty)}$.
\end{remark}

\begin{proof*}{Proof.}

  Take $v_0>0$ sufficiently large. Choose
  $\varepsilon$ so that
  \[
    \frac{n\lambda}{n+1}<\varepsilon<\frac{k-n-1}{n+1}.
  \]
  Fix $0<s_0<s_1<T/4$ and a nonzero piecewise linear function
  $0\leq\psi\leq1$ supported in $[s_0,s_1]$. On this interval the
  free solution $\bar x$ and its velocity are both positive.

  Suppose the particle crosses zero at time $t^{(i)}$ with velocity $v_i$.
  Put $\sigma_i=\tmop{sgn}(v_i)$, $R_i=|v_i|^{1/(n+1)}$ and $h_i=R_i^{-n}$.
  Until its next return to zero, prescribe
  \[
    f(t^{(i)}+h_i s)=-\sigma_i^{\,k+1}|v_i|^{-\varepsilon}\psi(s),
    \qquad s\geq0 .
  \]
  This formula gives a time function before the solution on the excursion
  is taken. Write $y_i(s)=\sigma_i x(t^{(i)}+h_i s)/R_i$.
  By the scaled estimate in Section 2, $y_i$ and $y_i'$ are uniformly
  close to $\bar x$ and $\dot{\bar x}$ on $[0,T]$ up to the first return.
  Hence both $y_i$ and $y_i'$ are bounded above and below by positive
  constants on $[s_0,s_1]$, and $t_i/h_i\to T/2$ as $|v_i|\to\infty$.
  In particular, $f$ is already zero before the turn and on the return.

  Using $\dot E=-f(t)x^k\dot x$ and changing variables to $s$, we obtain
  \[
    E_i=|v_i|^{-\varepsilon}R_i^{k+1}
      \int_{s_0}^{s_1}\psi(s)y_i(s)^k y_i'(s)\,\dd s .
  \]
  The two sign factors $\sigma_i^{k+1}$ cancel. The integral is between
  two positive constants independent of $i$, on either side of zero.
  In particular $|v_{i+1}|>|v_i|$, so the same construction applies
  at every return. With positive constants $c,C$ we have
  \[
    E_i\geq c(E^{(i)})^\alpha,\qquad
    t_i\leq C(E^{(i)})^{-\mu},\qquad
    \alpha=\frac{k+1}{2(n+1)}-\frac{\varepsilon}{2},\quad
    \mu=\frac{n}{2(n+1)} .
  \]
  The choice of $\varepsilon$ gives $\alpha+\mu>1$. By Lemma \ref{l3}(2),
  $t^{(\infty)}=\sum_i t_i<\infty$ and $E^{(i)}\to\infty$.
  The energy only increases while the pulse acts and is constant for the
  rest of the excursion. Thus $E(t)\to\infty$ as $t\uparrow t^{(\infty)}$.

  It remains to check the H\"{o}lder condition. Since $h_i\leq1$ and
  $|v_i|^{-\varepsilon}\leq h_i^\lambda$, the amplitude and Lipschitz
  constant on the $i$th interval are at most $h_i^\lambda$ and
  $C h_i^{\lambda-1}$, respectively. For two times $u<v$ in that interval,
  \[
     |f(v)-f(u)|\leq C\min\{h_i^\lambda,h_i^{\lambda-1}(v-u)\}
                       \leq C(v-u)^\lambda .
  \]
  If $u$ is on excursion $i$ and $v$ is on excursion $j>i$, then $f$
  vanishes at $t^{(i+1)}$ and $t^{(j)}$, and hence
  \[
    |f(v)-f(u)|\leq C\bigl((t^{(i+1)}-u)^\lambda+
                       (v-t^{(j)})^\lambda\bigr)\leq 2C(v-u)^\lambda .
  \]
  Set $f(t^{(\infty)})=0$. Comparison with $t^{(i+1)}$ gives the same
  estimate at the limit. Finally, $\|f\|_{C^0}\leq |v_0|^{-\varepsilon}\leq1$.
\end{proof*}

To place the blow-up at time $1$, we use a tail of the preceding
coefficient and extend it by zero. We recall the following elementary fact.

\begin{lemma}
  \label{l8}For equation \eqref{1} with any initial value, if $f$ is
  linear on $[0,t_0]$, then the solution exists uniquely throughout this interval.
\end{lemma}

\begin{proof*}{Proof.}
  Add $f(t)x^{k+1}/(k+1)$ and a sufficiently large constant to $E(t)$.
  The resulting energy $F$ satisfies $F\geq(1+E)/2$, since $k<2n+1$.
  Its derivative is $f'(t)x^{k+1}/(k+1)$, so $|\dot F|\leq CF$.
  The energy is therefore bounded on $[0,t_0]$ in both time directions.
\end{proof*}

\begin{proof*}{Proof of Theorem \ref{t2}.}
  Let $\varphi$ be the function of Theorem \ref{t6}, and take $N$
  such that $L=t^{(\infty)}-t^{(N)}<1$. On $[0,1]$ define
  \begin{equation}
    f(t)=\begin{cases}
       0,&0\leq t\leq 1-L,\\
       \varphi(t^{(N)}+t-1+L),&1-L<t\leq1 .
    \end{cases}
  \end{equation}
  At each join the values are zero. The endpoint estimate in the preceding
  proof applies across the joins, including the join at $1$ after periodic
  extension. Thus $f$ is $1$-periodic, $\lambda$-H\"{o}lder continuous and
  $\|f\|_{C^0}\leq1$.
  Starting at $(0,v_N)$ at time $1-L$, solve the free equation backwards
  to time $0$ and take that phase point as the initial value. On $[1-L,1)$
  the solution is exactly the translated tail, so it blows up at time $1$.
\end{proof*}

\begin{remark}
  The same construction gives any prescribed period and blow-up time.
  The continuation through earlier periods is explained after Theorem 5.
\end{remark}

\section{Further results}

So far, we have proven that the \textit{completeness} of equation $\eqref{1}$ is
directly associated with the $H \ddot{o} lder$ continuity of the
function $f$. Similar results hold for some variations of
equation \eqref{1}.

\begin{corollary}
  For a more general time-periodic Duffing-type equation \eqref{11},
if  each $f_i$ is $\lambda_i$-H\"{o}lder continuous with  $\lambda_i
  \geqslant \frac{i - n - 1}{n}$ for $i \geqslant n + 2$ or continuous for $i
  \leqslant n + 1$, then the solution of equation \eqref{11} remains bounded on
  any finite interval of time.
\end{corollary}

Theorem \ref{t2} shows that the threshold is sharp in each degree
$k$ with $n+2\leq k\leq2n$. For every $0<\gamma<(k-n-1)/n$, there
exists $f_k\in C^{0,\gamma}(S^1)$ such that \eqref{11}, with all other
coefficients zero, has a solution that blows up in finite time.

\begin{corollary}
  For equation
  \begin{equation} \label{e7}
    \ddot{x} + x^{2 n + 1} + p (x) + x^k f (t) = 0,
  \end{equation}
  with $n+2\leq k\leq2n$ and $p$ continuous, $p(x)=o(x^{2n+1})$
  as $|x|\to\infty$, for every $0<\lambda<(k-n-1)/n$
  there exists   a $ \lambda$-H\"{o}lder continuous 1-periodic function $f$
  satisfying $| f |_{C^0} \leqslant 1$ and initial conditions $\left\{
  \begin{array}{l}
    x (0) = x \\
    \dot{x} (0) = v_0
  \end{array} \right.$, such that a solution of equation \eqref{e7}
  blows up as $t \rightarrow 1$.
\end{corollary}

Here we use the potential $x^{2n+2}/(2n+2)+\int_0^x p(\xi)\,\dd\xi$
in the energy.

Furthermore, the index of $x$ in the equation is just to keep the exponential of
$x$ well-defined.  We can also remove this restriction with greater technical care.

\begin{Theorem }[complete]
  For equation
  \begin{equation}
    \ddot{x} + p (x) + \sum^n_{i = 0} q_i (x) f_{i } (t) = 0,
  \end{equation}
  let $p,q_i$ be continuous, with $a>1$ and $b_i<a$ for all $i$.
  If $p (x) = \Omega (\tmop{sgn} (x)  | x |^a)$, $q_i (x) = \Omega (| x
  |^{b_i}) \infixor \Omega (\tmop{sgn} (x)  | x |^{b_i})$, $f_{i }$ is
  a $\lambda_i$-H\"{o}lder continuous function with  $\lambda_i \geqslant
  \frac{2 b_i - a - 1}{a - 1}$ for $b_i >\frac{a+1}{2}$ or continuous for
  $b_i \leqslant \frac{a + 1}{2}$, then the solution remains bounded on any
  finite time interval.
\end{Theorem }

\begin{Theorem }[blow-up]
  For equation
  \begin{equation} \label{e9}
    \ddot{x} + p (x) + q  (x) f_{} (t) = 0,
  \end{equation}
  assume that $p,q$ are continuous, $a>1$, $b<a$ and $p (x) = \Omega (\tmop{sgn} (x)  | x |^a)$, $q (x) = \Omega (| x
  |^{b}) \infixor \Omega (\tmop{sgn} (x)  | x |^{b})$. Then, $\forall T, \tau >
  0,$ $\forall 0  < \lambda  < \frac{2 b - a - 1}{a - 1}$,
  there exists a $T$-periodic $ \lambda$-H\"{o}lder continuous function $f$ satisfying $| f |_{C^0} \leqslant 1$
 and initial conditions $\left\{
  \begin{array}{l}
    x (0) = x \\
    \dot{x} (0) = v_0
  \end{array} \right.$ depending on $f$,  such that
  a solution of equation \eqref{e9} blows up as $t \rightarrow \tau$. 
\end{Theorem }

We indicate the changes in the proofs of the last two theorems. The
relations denoted by $\Omega$ here are taken as $|x|\to\infty$. Write
$P(x)=\int_0^x p(\xi)\,\dd\xi$ and $E=\dot x^2/2+P(x)$.
At a zero with velocity $v$ put
\[
 R=|v|^{2/(a+1)},\qquad h=R^{-(a-1)/2}.
\]
On putting $x=Ry$ and $t=t^{(i)}+hs$, the restoring force becomes
$R^{-a}p(Ry)$, which converges to $\tmop{sgn}(y)|y|^a$ uniformly on
bounded $y$-intervals. This follows by using the asymptotic relation
for large $|Ry|$ and boundedness of $p$ on compact sets for the rest.
Similarly, $R^{-a}q_i(Ry)\to0$ uniformly there since $b_i<a$.
As the limiting restoring force is locally Lipschitz, the comparison
in Section 2 applies, also from an arbitrary high-energy phase by scaling
with $(2E)^{1/(a+1)}$. Indeed $P(x)\sim |x|^{a+1}/(a+1)$, so these
normalized initial phases approach the free orbit of energy $1/2$.
The return time is between constant multiples of $h$ and the turning
amplitude is between constant multiples of $R$.

For Theorem 4 the terms with $b_i\leq(a+1)/2$ contribute at most
$C(1+E)$ to $|\dot E|$. Throughout a high-energy excursion $E$ is
bounded above by $CR^{a+1}$ by the scaled comparison. For each higher
term the integral of $q_i(x)\dot x$ between consecutive zeros vanishes.
Subtracting the initial value of $f_i$ therefore bounds its net work by
$Ch^{\lambda_i}R^{b_i+1}$. The stated exponent gives
$h^{\lambda_i-1}R^{b_i+1}\le R^{a+1}$. Summing these estimates and
applying Lemma \ref{l3}(1) proves the assertion.

For Theorem 5 use the same $\psi$ as in Theorem \ref{t6}, with its support
strictly inside the outward branch of the new free orbit. Write
$\sigma=\tmop{sgn}(v)$. On this support $q(x)$ has the constant sign
of $q(\sigma R)$ for large $R$. Choose the pulse
$-\sigma\,\tmop{sgn}(q(\sigma R))h^\lambda\psi(s)$. There
$|x|$ is comparable to $R$, $|q(x)|$ to $R^b$ and $|\dot x|$ to $|v|$.
The energy gain is consequently between positive constant multiples
of $h^\lambda R^{b+1}$. In Lemma \ref{l3}(2) the exponents are now
\[
 \alpha=\frac{b+1-\lambda(a-1)/2}{a+1},\qquad
 \mu=\frac{a-1}{2(a+1)}.
\]
Their sum exceeds one precisely when $\lambda<(2b-a-1)/(a-1)$.
The H\"{o}lder estimate at the joins is the same as before.

Finally, take a tail of length $L<\min(T,\tau)$, place it on
$[\tau-L,\tau]$, and extend its coefficient by zero over the rest of
one period. Its periodic extension is piecewise linear on each compact
interval avoiding the accumulation times $\tau-jT$, $j\in\mathbb Z$.
To reach the initial time $0$ when $\tau>T$, continue the solution
backwards. Away from the accumulation times the argument of Lemma
\ref{l8} applies with $F=E+f(t)\int_0^x q(\xi)\,\dd\xi+C$,
since $\int_0^x q(\xi)\,\dd\xi=o(P(x))$ as $|x|\to\infty$.
Immediately to the right of each earlier accumulation time the
coefficient is zero, so the solution reaches it with a finite phase
point. Local existence for the continuous equation extends the solution
to its left. Only finitely many such times occur before reaching $0$.


\begin{thebibliography}{10}
\bibitem{zen} R. Dieckerhoff and E. Zehnder.
Boundedness of solutions via the twist-theorem.
\emph{Ann. Scuola Norm. Sup. Pisa Cl. Sci.} (4), 14(1):79--95, 1987.

\bibitem{ll} S. Laederich and M. Levi.
Invariant curves and time-dependent potentials.
\emph{Ergodic Theory Dynam. Systems}, 11(2):365--378, 1991.

\bibitem{ly} M. Levi and J. You.
Oscillatory escape in a Duffing equation with a polynomial potential.
\emph{J. Differential Equations}, 140(2):415--426, 1997.

\bibitem{little} J. Littlewood.
\emph{Some problems in real and complex analysis}.
D. C. Heath and Company Raytheon Education Company, Lexington, MA, 1968.

\bibitem{liu} B. Liu.
Boundedness for solutions of nonlinear periodic differential equations
via Moser's twist theorem. \emph{Acta Math. Sinica (N.S.)}, 8(1):91--98,
1992. A Chinese summary appears in Acta Math. Sinica 36 (1993), no.~2, 287.

\bibitem{morris} G. R. Morris.
A case of boundedness in Littlewood's problem on oscillatory differential equations.
\emph{Bull. Austral. Math. Soc.}, 14(1):71--93, 1976.

\bibitem{kam} J. Moser.
On invariant curves of area-preserving mappings of an annulus.
\emph{Nachr. Akad. Wiss. G\"ottingen Math.-Phys. Kl. II}, 1962:1--20, 1962.

\bibitem{MR1736994} Y. Wang.
Unboundedness in a Duffing equation with polynomial potentials.
\emph{J. Differential Equations}, 160(2):467--479, 2000.

\bibitem{wyou} Y. Wang and J. You.
Boundedness of solutions for polynomial potentials with $C^2$ time
dependent coefficients. \emph{Z. Angew. Math. Phys.}, 47(6):943--952, 1996.

\bibitem{yuan} X. Yuan. Invariant tori of Duffing-type equations.
\emph{J. Differential Equations}, 142(2):231--262, 1998.
\end{thebibliography}
\end{document}